\documentclass[11pt,a4paper]{article}
\usepackage[T1]{fontenc}
\usepackage{lmodern}
\usepackage[margin=24mm,footskip=30pt]{geometry}
\usepackage{amsmath,amsthm,amssymb,mathtools}
\usepackage{microtype,booktabs,enumitem}
\usepackage{tikz}
\usetikzlibrary{arrows.meta,calc,decorations.markings}
\usepackage[small,labelfont=normalfont,labelsep=period]{caption}
\usepackage[hidelinks,bookmarksnumbered]{hyperref}
\hypersetup{pdftitle={The maximum oriented diameter of bridgeless cubic graphs},
 pdfauthor={Jionghua Chang, Peter Dankelmann, Sonwabile Mafunda, Yuwan Zhang},
 pdfsubject={Strong orientations of cubic and subcubic graphs},
 pdfkeywords={oriented diameter, cubic graph, strong orientation, Hamilton cycle, edge cut}}
\numberwithin{equation}{section}
\newtheorem{theorem}{Theorem}[section]
\newtheorem{lemma}[theorem]{Lemma}
\newtheorem{corollary}[theorem]{Corollary}
\newtheorem*{conjecture}{Conjecture}
\DeclareMathOperator{\od}{odiam}
\DeclareMathOperator{\diam}{diam}
\newcommand{\fl}[1]{\lfloor #1\rfloor}
\newcommand{\casehead}[1]{\par\smallskip\noindent\textit{#1.}\enspace}
\newcommand{\parthead}[2]{\par\medskip\noindent\pdfbookmark[3]{#1}{#2}\textbf{#1.}\enspace}
\newcommand{\cut}{\partial}
\newcommand{\qedend}{\hfill\(\square\)}
\newcommand{\Trip}{K_{3,3}}
\definecolor{graphink}{HTML}{1C2D45}
\definecolor{routeink}{HTML}{00777C}
\definecolor{pathink}{HTML}{41546B}
\tikzset{
  diagram/.style={x=1cm,y=1cm,font=\normalsize,line cap=round,
    line join=round,every node/.style={inner sep=1.2pt,text=graphink}},
  point/.style={circle,fill=graphink,inner sep=0pt,outer sep=0pt,minimum size=5pt},
  markpoint/.style={circle,draw=graphink,fill=white,line width=1.05pt,
    minimum size=6.0pt,inner sep=0pt,outer sep=0pt},
  edge line/.style={draw=graphink,line width=.94pt},
  arrows at/.style={postaction={decorate},decoration={markings,
    mark=at position #1 with {\arrow{Stealth[length=6.45pt,width=5.45pt,inset=.48pt]}}}},
  directed/.style={edge line,arrows at=#1},directed/.default=.56,
  focus/.style={draw=routeink,line width=1.25pt,arrows at=#1},focus/.default=.56,
  crossing/.style={preaction={draw=white,line width=4.3pt}},
  accentlabel/.style={text=routeink}
}
\setlist[enumerate]{leftmargin=2.35em,topsep=4pt,itemsep=3pt,parsep=0pt}
\makeatletter
\renewcommand\section{\@startsection{section}{1}{0pt}%
  {-2.45ex plus -.6ex minus -.25ex}{1.15ex plus .2ex}%
  {\normalfont\fontsize{13}{16}\selectfont\bfseries}}
\renewcommand\subsection{\@startsection{subsection}{2}{0pt}%
  {-2.1ex plus -.5ex minus -.2ex}{.94ex plus .18ex}%
  {\normalfont\fontsize{11.5}{14}\selectfont\bfseries}}
\renewcommand\@seccntformat[1]{\csname the#1\endcsname.\enspace}
\makeatother
\newcommand{\affilmark}[1]{\textsuperscript{\normalfont\itshape #1}}
\newcommand{\authoremail}[1]{\href{mailto:#1}{\texttt{#1}}}
\begin{document}
\begingroup
\renewcommand{\thefootnote}{\fnsymbol{footnote}}
\begin{center}
{\Large\bfseries The maximum oriented diameter\\[1pt]
of bridgeless cubic graphs\par}
\medskip
{\large
Jionghua Chang\affilmark{a}\quad
Peter Dankelmann\affilmark{b,}\footnotemark\quad
Sonwabile Mafunda\affilmark{b,c}\quad
Yuwan Zhang\affilmark{a}\par}
\vspace{6pt}
{\small\itshape
\affilmark{a}\,Center for Combinatorics and LPMC, Nankai University, Tianjin 300071, China\\[2pt]
\affilmark{b}\,Department of Mathematics and Applied Mathematics, University of Johannesburg,\\
Johannesburg, South Africa\\[2pt]
\affilmark{c}\,Soka University of America, Aliso Viejo, California, USA\par}
\end{center}
\footnotetext{\,Corresponding author.\par
\noindent\hspace*{1.8em}\authoremail{jchang7@mail.nankai.edu.cn} (J.~Chang), \authoremail{pdankelmann@uj.ac.za} (P.~Dankelmann),\\
\hspace*{1.8em}\authoremail{smafunda@soka.edu} (S.~Mafunda), \authoremail{yuwanzhang2000@163.com} (Y.~Zhang).}
\endgroup
\begin{abstract}
The oriented diameter of a connected bridgeless graph is the minimum diameter of a strong orientation of the graph. We prove that the maximum oriented diameter of a connected simple bridgeless cubic graph of order $n$ is $\lfloor 3n/4\rfloor$. For each even $n\ge4$ the maximum is attained by a Hamiltonian graph. The proof uses induction on the order. We first reduce the graph to one containing an induced cycle whose deletion leaves a connected bridgeless graph. In putting the cycle back, we also control the lengths of directed cycles through certain prescribed edges. We give a separate proof for Hamiltonian graphs that allows vertices of degree two.
\end{abstract}


\section{Introduction}
An orientation $D$ of a graph $G$ is obtained by assigning a direction to each edge of $G$. For $x,y\in V(G)$, let $d_D(x,y)$ be the length of a shortest directed $x$--$y$ path in $D$, with $d_D(x,y)=\infty$ if there is no such path. The diameter of $D$ is the maximum of $d_D(x,y)$ over all ordered pairs of vertices. An orientation of finite diameter is \emph{strong}. By a theorem of Robbins~\cite{Robbins}, a connected graph admits a strong orientation if and only if it has no bridge. The least diameter of a strong orientation of such a graph $G$ is its \emph{oriented diameter}, denoted by $\od(G)$.

Let $f(d)$ be the largest oriented diameter of a connected bridgeless graph of diameter $d$. Chv\'atal and Thomassen~\cite{CT} proved that $f(d)$ lies between $\lceil d^2/2\rceil+d$ and $2d^2+2d$. Ai, Chen, Feng, Lei, Lin, Ren, Wang and Zheng~\cite{ACFetal} reduced the upper bound to $\lceil d^2/2\rceil+d+18$ for $d\ge2$. In terms of the domination number $\gamma$, Wang and Chen~\cite{WC} proved the bound $\lceil(7\gamma+1)/2\rceil$ conjectured by Kurz and L\"atsch~\cite{KL}.

Here we are concerned with the order $n$ and the minimum degree $\delta$. Erd\H{o}s, Pach, Pollack and Tuza~\cite{EPPT} proved that the diameter of a connected graph of minimum degree $\delta\ge2$ is at most $3n/(\delta+1)-1$. For the oriented diameter, Bau and Dankelmann~\cite{BD} obtained the bound $11n/(\delta+1)+9$ and gave examples showing that the coefficient of $n/(\delta+1)$ cannot be less than three. Surmacs~\cite{Surmacs} reduced the coefficient to seven. Cochran and Wang~\cite{CW} obtained the bound $(3+\varepsilon)n/(\delta-2)+C_\varepsilon$ for $\delta\ge3$ and $n$ sufficiently large. They conjectured that an upper bound of $3n/(\delta+1)+C$ holds for some absolute constant $C$. Ai, Chen and Feng~\cite{ACF} proved their conjecture with $C=10^{17}$.

For cubic graphs the leading term in this last bound is $3n/4$. We determine the maximum for every admissible order.

\begin{theorem}\label{main}
Every connected simple bridgeless cubic graph $G$ of order $n$ satisfies
\[
                 \od(G)\le \left\lfloor\frac{3n}{4}\right\rfloor .
\]
For every even integer $n\ge4$ there is a Hamiltonian cubic graph of order $n$ attaining equality.
\end{theorem}

A graph is \emph{subcubic} if its maximum degree is at most three. Each vertex of a nontrivial connected bridgeless subcubic graph has degree two or three. In the Hamiltonian case there is a short direct argument which takes account of both degrees.

\begin{theorem}\label{ham}
Let $G$ be a simple Hamiltonian subcubic graph of order $n$ with $h$ vertices of degree two. Then
\[
                   \od(G)\le \left\lfloor\frac{3n+h}{4}\right\rfloor .
\]
\end{theorem}

The following consequence of the proof of Theorem~\ref{main} differs from Theorem~\ref{ham} by at most one.
\begin{corollary}\label{sub}
Let $G$ be a connected simple bridgeless subcubic graph of order $n$ with $h$ vertices of degree two. Then
\[
                   \od(G)\le \left\lfloor\frac{3n+h+2}{4}\right\rfloor .
\]
\end{corollary}

A \emph{diamond} is a copy of $K_4$ with an edge deleted. Replacing an edge by a diamond adds four vertices and lengthens a passage by three. A path between two vertices in the same diamond may have to leave it and return. We show how to recover the extra step this can cost by avoiding another diamond.

In a smallest counterexample, after replacing certain diamonds by edges, we find an induced cycle $C$ of length $c$ with connected bridgeless complement. Deleting $C$ and suppressing the $c$ resulting vertices of degree two removes $2c$ vertices. Induction would thus save $3c/2$ steps. Restoring the suppressed vertices costs $c$ steps, leaving $c/2$ for the cycle. Parallel edges complicate this count, and the cases $c=4,5$ require particular care.

\section{Terminology and notation}
Graphs are finite and simple unless stated otherwise. Write $\cut_G S$ for the edges with exactly one end in $S$, and call the two sides of an edge cut its \emph{shores}. We write $G-C$ for $G-V(C)$. Paths in an orientation are directed. Reversing all arcs preserves diameter and exchanges entrances with exits.

The vertices of degree two in a diamond are its \emph{ends}. In a connected cubic graph other than $K_4$, every diamond is induced and each end has one outside neighbour.

To \emph{expand} an edge $uv$, delete it, take a new diamond with ends $s,t$, and join $u$ to $s$ and $t$ to $v$. We shall keep track of the edges still to be expanded by calling them \emph{prescribed edges}. In an orientation, a \emph{return path} for $u\to v$ is a path from $v$ to $u$.

\section{Maximum oriented diameter of Hamiltonian cubic graphs}\label{sec:examples}
\subsection{Extremal examples for every even order}

\begin{lemma}\label{lower}
Let $D$ be a strong orientation of a cubic graph containing an induced diamond. Let $s$ and $t$ be its ends, with the edge entering the diamond at $s$ and the edge leaving it at $t$. Let $R$ be the length of a shortest $t$--$s$ path through the complement of the diamond, including the two edges of the cut. Then $\diam(D)\ge R+2$.
\end{lemma}
\begin{proof}
Suppose that $\diam(D)\le R+1$. From the out-neighbour of $t$ outside the diamond it takes at least $R-1$ steps to enter the diamond at $s$. Hence $s$ reaches each vertex of the diamond in at most two steps. Likewise each vertex reaches $t$ in at most two steps. In particular, there is a path $s\to p\to t$. Let $q$ be the fourth vertex.

If $s\to q\to t$, a path going against the direction of $pq$ must use the external path and at least two further edges. If $s\to q\leftarrow t$, the only way out of $q$ is by $q\to p\to t$, so $d_D(q,s)\ge R+2$. Reversing all arcs deals with $s\leftarrow q\to t$. Finally, if $s\leftarrow q\leftarrow t$, the two bounds $d_D(s,q)\le2$ and $d_D(q,t)\le2$ force opposite directions on $pq$.
\end{proof}

For $k\ge2$ take $k$ disjoint diamonds with ends $s_i,t_i$ and add the edges $t_i s_{i+1}$, with subscripts taken modulo $k$. This is the cubic case of the example in~\cite{ACF} obtained by replacing every third vertex of a $3k$-cycle by a clique of order $\delta-1$. For order $4k+2$ replace one diamond by $\Trip-ab$, where $a,b$ are the ends of the missing edge. Both graphs are Hamiltonian. In a diamond use a spanning path between its ends. In $\Trip-ab$ with vertex classes $\{a,x,y\}$ and $\{b,u,v\}$ use $a,u,x,v,y,b$.

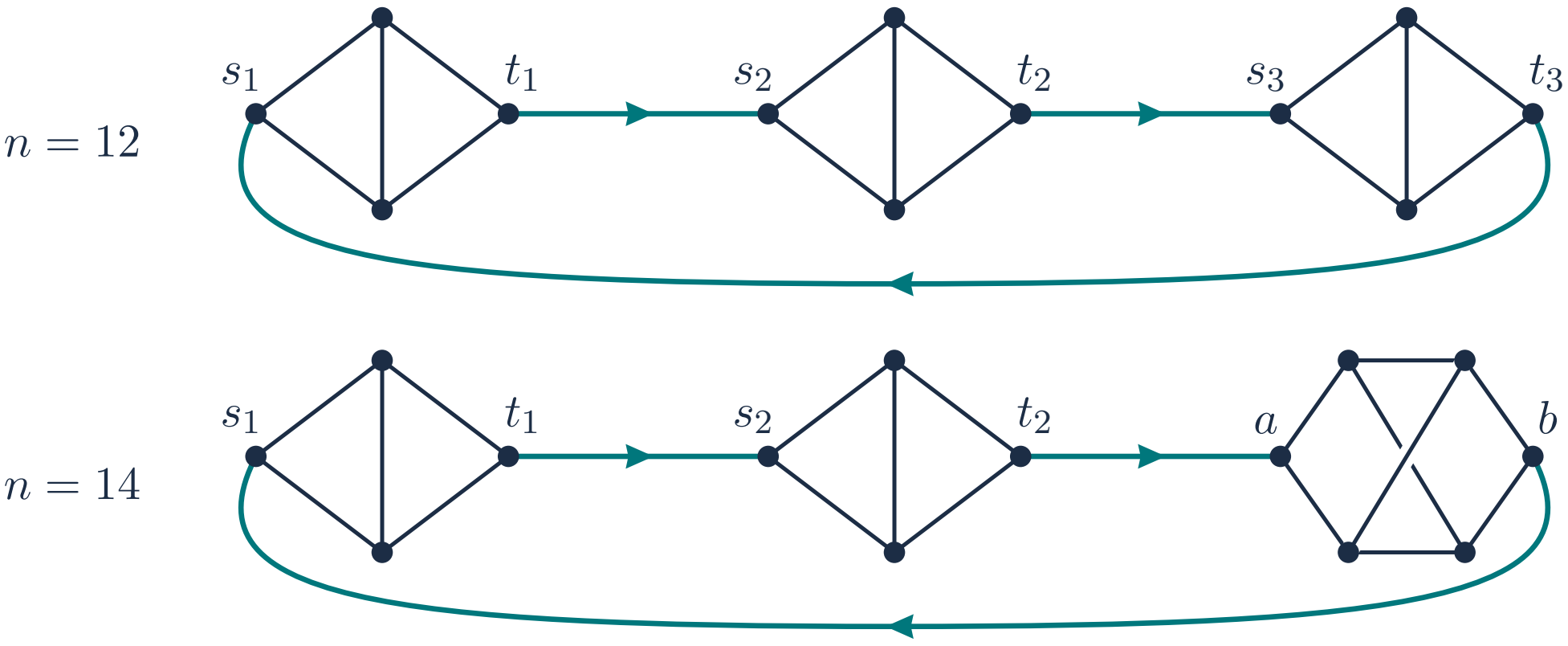
\begin{figure}[htbp]
\centering
\begin{tikzpicture}[diagram]
  % The last block in the second row is K_{3,3}-ab.
  \foreach \row in {0,1}{
    \begin{scope}[shift={(0,-2.82*\row)}]
      \pgfmathtruncatemacro{\order}{12+2*\row}
      \node[anchor=east] at (-.90,-.23) {$n=\order$};
      \draw[focus] (2.08,0)--(4.22,0);
      \draw[focus] (6.30,0)--(8.44,0);
      \draw[focus=.506] (10.52,0)
        .. controls (11.13,-1.18) and (9.48,-1.40) .. (5.26,-1.40)
        .. controls (1.04,-1.40) and (-.61,-1.18) .. (0,0);
      \foreach \block in {0,1,2}{
        \begin{scope}[shift={(4.22*\block,0)}]
          \pgfmathtruncatemacro{\test}{\block+\row}
          \pgfmathtruncatemacro{\idx}{\block+1}
          \ifnum\test<3
            \draw[edge line] (0,0)--(1.04,.79)--(2.08,0)--(1.04,-.79)--cycle
                             (1.04,.79)--(1.04,-.79);
            \foreach \height in {-.79,.79} \node[point] at (1.04,\height) {};
            \node[above] at (-.12,.14) {$s_{\idx}$};
            \node[above] at (2.20,.14) {$t_{\idx}$};
          \else
            \draw[edge line] (0,0)--(.56,.79)--(1.52,.79)--(2.08,0)
               --(1.52,-.79)--(.56,-.79)--cycle (.56,.79)--(1.52,-.79);
            \draw[edge line,crossing] (.56,-.79)--(1.52,.79);
            \foreach \x in {.56,1.52} \foreach \y in {-.79,.79}
              \node[point] at (\x,\y) {};
            \node[above] at (-.12,.14) {$a$};
            \node[above] at (2.20,.14) {$b$};
          \fi
          \node[point] at (0,0) {};
          \node[point] at (2.08,0) {};
        \end{scope}
      }
    \end{scope}
  }
\end{tikzpicture}
\caption{Extremal graphs of orders $12$ and $14$. The joining edges have a common cyclic direction in every strong orientation, up to reversal.}\label{fig:ring}
\end{figure}

Each copy has one edge entering and one leaving, so the joining edges have a common cyclic direction (Figure~\ref{fig:ring}). A return in Lemma~\ref{lower} uses all $k$ joining edges, at least two edges in each other diamond and at least three in $\Trip-ab$ when present. Thus the respective lower bounds are
\[
                  k+2(k-1)+2=3k,\qquad k+2(k-2)+3+2=3k+1.
\]

For $n=4$ take $K_4$. In every strong orientation two vertices have outdegree one. The one pointing to the other cannot reach both remaining vertices in two steps. For $n=6$ take the triangular prism with triangles $a_1a_2a_3$ and $b_1b_2b_3$. Up to reversal and relabelling, the joining arcs are $b_1\to a_1$, $a_2\to b_2$ and $a_3\to b_3$. If the diameter is at most three, a path of length at most three from $b_i$ to $a_j$, for $i,j\in\{2,3\}$, must be $b_i,b_1,a_1,a_j$. Thus $a_1\to a_2$ and $a_1\to a_3$. We may suppose $a_2\to a_3$. Every $a_3$--$a_2$ path must then visit $b_3,b_1,a_1$ in that order, a contradiction.

\subsection{An upper bound for Hamiltonian subcubic graphs}
\begin{proof}[Proof of Theorem~\ref{ham}]
Fix a Hamilton cycle $C$. The edges off $C$ form a matching. We call them chords. If there are none, direct $C$ cyclically. Otherwise, among all chords choose $st$ for which the distance on $C$ between $s$ and $t$ is greatest. Write the two $s$--$t$ paths on $C$ as
\[
   s,x_1,\ldots,x_a,t \quad\text{and}\quad s,y_1,\ldots,y_b,t,
   \qquad 1\le a\le b,\qquad a+b+2=n.
\]
Direct both paths from $s$ to $t$ and direct $st$ from $t$ to $s$. We refer to the paths as the two arms. On each arm direct the chords towards increasing indices. Order the $c$ chords between the arms by the indices of their ends on the $x$-arm. Direct the first $k=\lfloor c/2\rfloor$ from the $x$-arm to the $y$-arm, and the others in the reverse direction. The resulting orientation $D$ is strong, since every vertex can reach $t$ and is reachable from $s$. Figure~\ref{fig:arms} illustrates the construction.

\begin{figure}[htbp]
\centering
\begin{tikzpicture}[diagram]
  \coordinate (s) at (-6.10,0);
  \coordinate (t) at (6.10,0);
  \foreach \i/\theta in {1/150,2/126,3/102,4/78,5/54,6/30}{
    \coordinate (x\i) at ({6.10*cos(\theta)},{1.59*sin(\theta)});
    \coordinate (y\i) at ({6.10*cos(\theta)},{-1.59*sin(\theta)});
  }
  \draw[directed=.507] (t)--(s);
  \foreach \a/\b in {180/150,150/126,126/102,102/78,78/54,54/30,30/0}{
    \foreach \sign in {1,-1}{
      \draw[directed] ({6.10*cos(\a)},{\sign*1.59*sin(\a)})
        arc[start angle=\sign*\a,end angle=\sign*\b,x radius=6.10cm,y radius=1.59cm];
    }
  }
  % The chords form a matching, including the chord t -> s.
  \draw[focus=.515] (x2) .. controls +(.65,1.69) and +(-.65,1.69) .. (x5);
  \draw[focus=.515] (y2) .. controls +(.92,-1.81) and +(-.72,-2.31) .. (y6);
  \foreach \u/\v/\pos in {x1/y1/.78,x3/y3/.68,y4/x4/.68,y5/x6/.395}
    \draw[focus=\pos,crossing] (\u)--(\v);
  \foreach \n in {s,t,x1,x2,x3,x4,x5,x6,y1,y2,y3,y4,y5,y6}
    \node[point] at (\n) {};
  \node[left=4pt] at (s) {$s$}; \node[right=4pt] at (t) {$t$};
  \foreach \i/\dx in {1/-.19,2/-.23,3/0,4/0,5/.23,6/.19}
    \node[above=4.2pt,xshift=\dx cm] at (x\i) {$x_{\i}$};
  \foreach \i/\dx in {1/-.19,2/-.23,3/0,4/0,5/0,6/.28}
    \node[below=4.2pt,xshift=\dx cm] at (y\i) {$y_{\i}$};
  \pgfresetboundingbox
  \path[use as bounding box] (-6.76,-2.66) rectangle (6.76,2.62);
\end{tikzpicture}
\caption{The two directed $s$--$t$ paths and the return arc $t\to s$. The chords between the paths are ordered along the upper path.}\label{fig:arms}
\end{figure}
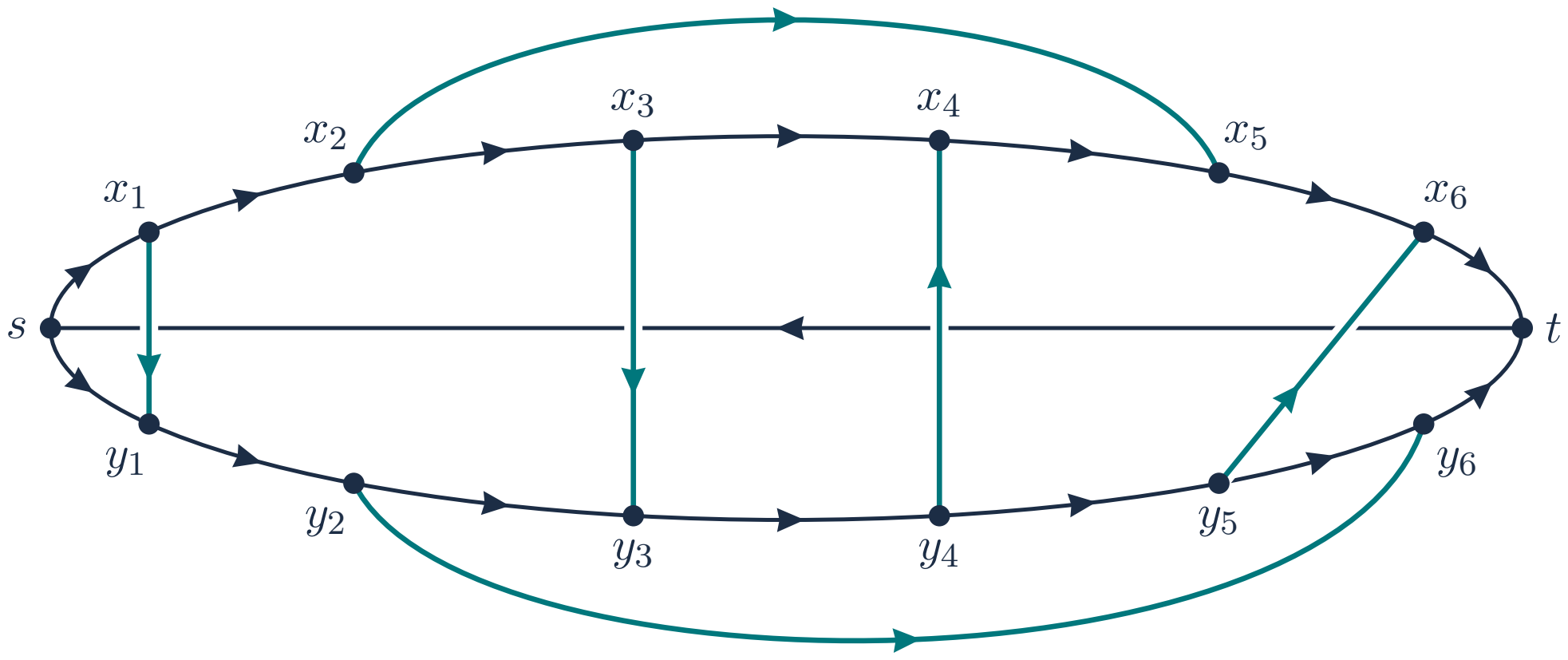

Consider an arm with internal vertices $z_1,\ldots,z_m$, of which $r$ have degree two. Put $A=(3m+c+r)/4$. For $p\le q$ let $P$ be a shortest path from $z_p$ to $z_q$ using only edges of this arm and chords on it, always going forward. Let $j$ count the vertices outside the interval $[p,q]$ on this arm which have degree two or are incident with a chord to the other arm. Then
\begin{equation}\label{forward}
                         |V(P)|\le A-j .
\end{equation}
Indeed, each chord on this arm unused by $P$ has an end off $P$, by shortestness. These ends are distinct. Each used chord skips at least one vertex, and the skipped intervals are disjoint. Neither count includes any of the $j$ vertices. The two counts may overlap, whence
\[
            (m-c-r)/2\le 2\big(m-|V(P)|-j\big).
\]
This proves~\eqref{forward}. In particular, if $c_{<p}$ and $c_{>p}$ count the ends of chords to the other arm strictly before and after $z_p$, respectively, then
\begin{equation}\label{armends}
           d_D(s,z_p)\le A-c_{>p},\qquad d_D(z_p,t)\le A-c_{<p}.
\end{equation}

Write $A_x,A_y$ for the two values of $A$ and $B=(3n+h)/4$. To go from $x_p$ to $y_q$ we can use $x_i\to y_j$ if $p\le i$ and $j\le q$. In that case at least $c-k$ ends of chords between the arms follow $x_i$ on the first arm. Applying~\eqref{forward} to the two paths joined by the chord gives length at most $A_x+A_y-1-(c-k)$. If no such arc is available, each of the first $k$ chords has its $x$-end before $x_p$ or its $y$-end after $y_q$. By~\eqref{armends} the path via $t\to s$ has length at most $A_x+A_y+1-k$. In going from $y_q$ to $x_p$, an available chord $y_j\to x_i$ has at least $k$ chord ends preceding $x_i$ on the $x$-arm. If none is available we have $c-k$ deductions on the path via $t\to s$. Both distances are thus at most
\[
        A_x+A_y+1-k=B-\tfrac12+c/2-\lfloor c/2\rfloor\le B.
\]
For a pair with one end in $\{s,t\}$ and the other internal to an arm, the bound $A+1\le B$ follows from~\eqref{armends}, since the other arm has at least $c$ internal vertices. Also $d_D(t,s)=1$ and $d_D(s,t)\le a+1\le n/2$. On either arm~\eqref{forward} suffices for pairs in increasing order. For $p>q$ we have $d_D(x_p,x_q)\le a+2-p+q\le a+1$.

It remains to go from $y_p$ to $y_q$ when $p>q$. If $y_i y_j$ is a chord with $i<j$, then $j-i\le a+1$. Indeed, the other segment of $C$ between these vertices has length at least $a+3$, and we chose $st$ to maximize the shorter length. Join shortest forward paths from $y_p$ to $t$ and from $s$ to $y_q$ by $t\to s$. The result is a path $P$ since the two index intervals are disjoint. Put $L=|E(P)|$ and let $h_P$ count its vertices of degree two. Write $e_1$ for the number of edges of $G[V(P)]$ off $P$ and $e_2$ for the number of edges of $G-V(P)$. Counting the edges of $\cut_G V(P)$ from its two sides gives
\[
 3(L+1)-h_P-2(L+e_1)=3(n-L-1)-(h-h_P)-2e_2,
\]
and hence
\begin{equation}\label{chordcount}
               4L=3n-h+2h_P-6+2(e_1-e_2).
\end{equation}
An extra edge within either forward path would shorten it. Thus each chord counted by $e_1$ joins $y_i$ to $y_j$ with $p-a-1\le i\le q<p\le j$. There are at most $a+1$ such indices $i$, each incident with at most one chord. The only further edge possible is $y_qy_p$ when $p=q+1$. Consequently $e_1\le a+2$. The $a$ internal vertices of the first arm give $e_2\ge a-1$. Now~\eqref{chordcount} yields $4L\le3n+h$, as required.
\end{proof}

\section{Maximum oriented diameter of bridgeless cubic graphs}\label{sec:reduce}

\subsection{Diamonds in a smallest counterexample}\label{ss:dia}

\begin{lemma}\label{expand}
Let $D$ be a strong orientation of a graph $J$ with $\diam(D)\le T$, and let $S$ be a set of $h$ prescribed edges. Suppose that each arc of $S$ has a return path of length at most $T-1$, or a return path of length at most $T+2$ missing at least one other edge of $S$. Then the graph obtained by expanding all edges of $S$ has oriented diameter at most $T+3h$. The number $T$ need not be integral.
\end{lemma}
\begin{proof}
For $u\to v$ in $S$ direct the new edges as
\[
           u\to s,\qquad s\to\{p,q\}\to t,\qquad t\to v,
\]
where $p,q$ are the other two vertices. Direct $pq$ arbitrarily. Replacing an arc on a path costs three extra edges. From $u$ to any vertex of the diamond and from any such vertex to $v$ we need at most three edges.

Unless both endpoints are in one new diamond, leave the initial diamond and enter the final one as needed, lifting a shortest path in $D$ between these portions. It cannot use the arc ending at its first vertex or the arc starting at its last. Thus each expansion costs at most three steps.

Inside one diamond, use an internal path if possible. Otherwise the portions to $t$ and from $s$ have combined length at most two. Adding the two cut edges, the return and its expansions gives at most
\[
      4+(T-1)+3(h-1)=4+(T+2)+3(h-2)=T+3h,
\]
using the second expression when the return misses another prescription.
\end{proof}

Put $B(n)=\fl{3n/4}$. For the rest of the proof of the upper bound in Theorem~\ref{main}, let $G$ be a counterexample of minimum order $n$. We shall repeatedly use
\begin{equation}\label{ind}
 B(n)-B(n-4)=3,\qquad B(n)-B(n-2)\ge1,\qquad B(n)-B(n-6)\ge4 .
\end{equation}
A connected bridgeless subcubic graph has no cut vertex, as each resulting component would need two edges to that vertex. Thus a two-edge cut of $G$ has distinct ends on each shore. Replacing either shore by a diamond preserves simplicity and bridgelessness, by extending cycles through the cut. Contraction also preserves bridgelessness, since cuts lift. We check simplicity separately.

Write $d$ for the diameter obtained by minimality in a smaller graph. For a replacement diamond, $R\le d-2$ by Lemma~\ref{lower}. A passage through the diamond uses at least two internal edges. So does a path from outside to its exit or from its entrance to the outside. Thus when restoring a shore we charge only the excess over two for a passage or an end portion, comparing a new initial vertex with the old entrance and a new target with the old exit.

Theorem~\ref{ham} excludes $G=K_4$. Thus distinct diamonds are disjoint. The two middle vertices have no neighbours outside the diamond, and neither end lies in a triangle outside it.

\casehead{Two diamonds joined by an edge}
Two joining edges give a Hamiltonian graph. Otherwise replace the pair by one diamond. Restoring the pair in series as in Lemma~\ref{expand} gives six levels, counting each middle pair as one. A passage takes five steps. For vertices in reverse order or on one level, going round the outside takes at most $R+5\le d+3$ steps. This suffices by~\eqref{ind}.

\casehead{Two diamonds with the same outside neighbours $p,q$}
If $pq$ is absent, replace the ten vertices by one diamond, saving six vertices. Restore both branches from entrance $p$ to exit $q$. Each passage takes four steps. Between internal vertices one can go via $q,p$ in at most $3+R+3\le d+4$ steps, as required. If $pq$ is present, $n=10$. Direct both branches as above and add $q\to p$. Now $R=1$ and the same count gives seven.

\casehead{A diamond with adjacent outside neighbours}
Let $E$ consist of a diamond and its adjacent outside neighbours $p,q$. After replacing $E$ by a diamond, restore both $pq$ and the branch through the original diamond from entrance $p$ to exit $q$. The passage shortens to one step. End portions cost at most three steps, increasing by at most one. Inside $E$ use the forward branch or go round the outside in at most $R+4\le d+2$ steps.

Copies of $E$ are disjoint. By the first case neither diamond can meet the other's outside neighbours. At a common outside neighbour the third edge would have to be the edge joining the two outside neighbours for both diamonds, contrary to the second case. Two disjoint copies can be replaced simultaneously. Their restoration costs at most two extra steps in total, since a return through the other copy can only shorten. This contradicts~\eqref{ind}.

Keep this possible copy of $E$ and replace every other diamond by a prescribed edge between its outside neighbours. Call the resulting graph $J$. The preceding cases ensure that $J$ is simple, and shortening cycles shows that it is bridgeless. It is cubic. Before reducing a subgraph we may expand all prescribed edges outside it. These diamonds then belong to the smaller graph. Only the remaining prescriptions require Lemma~\ref{expand}.

\par\smallskip\noindent
We can exclude $J=K_4$. Use the directed cycle $01230$ and the arcs $0\to2$, $1\to3$. Only $1\to2$ has no return of length two. Label it unprescribed if possible. Otherwise its return $2,3,0,1$ misses both chords. Apply Lemma~\ref{expand} with $T=3$.

Suppose now that a diamond of $J$ has $h\ge1$ prescribed internal edges. Expand all other prescribed edges. The resulting graph has order $n-4h$. In its strong orientation given by minimality, let $s,t$ be the entrance and exit of the diamond and $p,q$ its remaining vertices. If any of the four edges joining $\{s,t\}$ to $\{p,q\}$ is prescribed, we may assume that $ps$ is prescribed by reversing all arcs if necessary and interchanging $p$ and $q$. Use the arcs
\[
             s\to q\to p\to s,\qquad p\to t,\qquad q\to t.
\]
The distances from $s$ and to $t$ within the diamond are at most two. By the comparison in Section~\ref{ss:dia}, all distances with at least one end outside are still at most $d$. Internal distances are at most $\max\{3,R+2\}\le d$. The three arcs of the triangle have returns of length two and $q\to t$ has a return of length $R+1$. Only $p\to t$ may require $R+2$ steps. If it is prescribed, so is $ps$, which the return via $s,q,p$ misses. Lemma~\ref{expand} with $T=d$ now gives a contradiction. A diamond with no prescribed internal edge was already present in $G$. Consequently the only possible diamond in $J$ belongs to the copy of $E$ retained above.

\subsection{Triangles and copies of \texorpdfstring{$K_{2,3}$}{K2,3} in the reduced graph}\label{ss:tri}
In replacing a vertex by a triangle we attach its incident arcs to distinct vertices, called entrances or exits according to the arc directions.

\begin{lemma}\label{tri}
In a strong orientation $D$ of a simple cubic graph with $\diam(D)=d$, replace distinct vertices $P,Q$ by triangles. Prescribe any subset of the six new edges. One triangle can be oriented cyclically and the other transitively so that the diameter is at most $d+3$. Every prescribed arc has a return of length at most $d+2$, or one of length at most $d+3$ missing another prescribed edge.
\end{lemma}
\begin{proof}
Choose shortest paths $A$ from $Q$ to $P$ and $B$ from $P$ to $Q$ in $D$. At each triangle their union specifies an entrance and an exit. Let $e_P,e_Q$ join the respective pairs. By symmetry we may assume that if any edge outside $\{e_P,e_Q\}$ is prescribed, one such edge lies at $P$. By reversal assume $Q$ has two exits.

Orient the triangle at $P$ cyclically so that $e_P$ leads from the specified entrance to the specified exit. At $Q$ let $a$ be the entrance, $b_1$ the exit used by $A$, and $b_2$ the other exit. Direct $a\to b_2\to b_1$ and $a\to b_1$. Thus the closed walk $AB$ uses just one step at each triangle (Figure~\ref{fig:tri}).

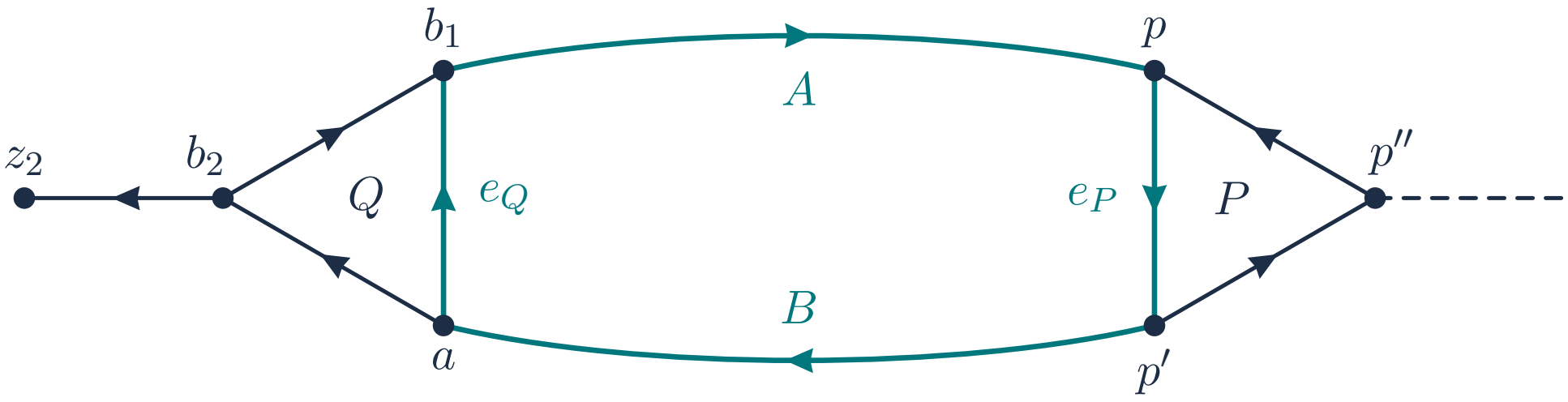
\begin{figure}[htbp]
\centering
\begin{tikzpicture}[diagram]
  \coordinate (a) at (-2.90,-1.04);
  \coordinate (b1) at (-2.90,1.04);
  \coordinate (b2) at (-4.70,0);
  \coordinate (z2) at (-6.32,0);
  \coordinate (p) at (2.90,1.04);
  \coordinate (r) at (2.90,-1.04);
  \coordinate (w) at (4.70,0);
  \foreach \u/\v in {a/b2,b2/b1,b2/z2,r/w,w/p}
    \draw[directed] (\u)--(\v);
  \draw[edge line,dash pattern=on 3.6pt off 3pt] (w)--(6.32,0);
  % The two paths and the two edges form the highlighted closed walk.
  \draw[focus] (a)--(b1);
  \draw[focus=.52] (b1) .. controls + (1.58,.38) and +(-1.58,.38) .. (p);
  \draw[focus] (p)--(r);
  \draw[focus=.52] (r) .. controls +(-1.58,-.38) and +(1.58,-.38) .. (a);
  \foreach \v in {a,b1,b2,z2,p,r,w} \node[point] at (\v) {};
  \node[above=4pt] at (b1) {$b_1$};
  \node[below=4pt] at (a) {$a$};
  \node[above=4pt,xshift=-4pt] at (b2) {$b_2$};
  \node[above=4pt] at (z2) {$z_2$};
  \node[above=4pt] at (p) {$p$};
  \node[below=4pt] at (r) {$p'$};
  \node[above=4pt,xshift=4pt] at (w) {$p''$};
  \node at (-3.53,0) {$Q$}; \node at (3.53,0) {$P$};
  \node[accentlabel] at (-2.40,0) {$e_Q$};
  \node[accentlabel] at (2.40,0) {$e_P$};
  \node[accentlabel] at (0,.89) {$A$};
  \node[accentlabel] at (0,-.89) {$B$};
\end{tikzpicture}
\caption{The highlighted walk follows $A$ and $B$, which may intersect outside the triangles. The dashed edge may have either direction in $D$.}\label{fig:tri}
\end{figure}

Project each triangle to its original vertex and lift a shortest path in $D$. This costs at most two extra steps at $P$ and one at $Q$, even at endpoints. The only exception is a start at $b_i$. Then take its external arc $Q\to z_i$ first and lift a shortest path from $z_i$ to the projected target. Only a path visiting both $P$ and $Q$ needs attention. If it ends at $Q$, the target is either $a$, costing nothing at $Q$, or an exit. Among exits only $(b_1,b_2)$ remains, as $b_2\to b_1$.

For $i=2$ any remaining path leaves $Q$ towards $z_1$, since it cannot revisit $z_2$. Start with $b_2\to b_1$ and follow that suffix. This costs at most $1+d+2$ steps. For $i=1$, the path must meet $P$ before $Q$, since $A$ shows that $d_D(z_1,P)=d_D(Q,P)-1$. Replace the portion from $z_1$ through $P$ to $Q$ by the suffix of $A$ followed by $B$. Its length in $D$ is unchanged and we pay only one step at $P$. Together with the first arc and at most one step at $Q$, the increase is at most three.

Each internal arc at $P$ has a two-step return. For an internal arc at $Q$ with head $b_i$, follow $Q\to z_i$ and a shortest $z_i$--$Q$ path. If this avoids $P$, the return costs at most $1+d+1$. Otherwise $|E(A)|+|E(B)|\le d+1$, so $AB$ takes $b_1$ to $a$ in at most $d+2$ steps, returning $e_Q$. For the other two arcs prepend $b_2\to b_1$ or append $a\to b_2$. If either is prescribed, both walks miss a prescribed edge at $P$ distinct from $e_P$.
\end{proof}

A triangle outside a diamond has three distinct outside neighbours and is disjoint from every other triangle. It also avoids $E$, since a common neighbour of the two outside vertices of $E$ would have its third edge a bridge.

Suppose $E$ and such a triangle occur. Expand all prescriptions except the $h$ inside the triangle. Replace $E$ by a diamond and contract the triangle. This gives a simple graph of order $n-4-4h$. Restore the triangle cyclically. If the external return of length $R$ for the replacement diamond visits the contracted vertex, choose the cyclic direction giving it a one-step passage. Restore $E$ as in Section~\ref{ss:dia}. A lifted path pays at most two extra steps in the triangle and at most one at an end in $E$. Within $E$ the bound is $\max\{4,R+1+4\}\le d+3$. Triangle arcs have two-step returns, so Lemma~\ref{expand} applies with $T=d+3$.

If two disjoint triangles have at most one edge between them, leave prescribed only the $h$ edges inside the two triangles, expanding all others. Contract both triangles. The resulting graph is simple and has order $n-4-4h$. Lemmas~\ref{tri} and~\ref{expand} give an orientation of $G$ of diameter at most $d+3+3h\le B(n)$.

Suppose two or three edges join the triangles $012,345$, with $13,24$ among them. The four vertices $1,2,4,3$ form a square, with $0$ and $5$ each joined to two of its vertices. We give a reduction that also works when the two neighbours of each of these ends are opposite on the square.

Write $s,t$ for the ends and $A,B$ for their respective pairs of neighbours on the square. Expand all prescriptions except the $h$ within these six vertices. If $st$ is absent, replace the six vertices by a diamond. The resulting graph has order $n-2-4h$. Name the ends so that $s$ is the entrance on restoration. Put $T=d+1$, so $R+3\le T$ by Lemma~\ref{lower}. If $st$ is present, the six vertices form all of $J$. Direct $t\to s$ and put $R=1$, $T=4$.

Direct the square cyclically and use $s\to A$ and $B\to t$. In either cyclic direction, at most two steps on the square suffice to reach any vertex from $A$, or to reach $B$ from any vertex, since each pair occupies two of the four positions. Some arc goes from $A$ to $B$. Thus distances from $s$ or to $t$ are at most three, including a passage from $s$ to $t$. By Section~\ref{ss:dia} this costs at most one extra step for paths with an end outside. On the square three steps suffice. Among the six vertices only a start at $t$ or a target at $s$ can require the return of length $R$, giving at most $R+3\le T$ steps.

The square edges and $t\to s$ when present have three-step returns. For the four remaining edges use a cycle consisting of
\[
                 s\to a,\qquad a\leadsto b\text{ on the square},\qquad b\to t
\]
and the return from $t$ to $s$, where $a\in A$, $b\in B$. If just one of the four is prescribed, include it and choose the cyclic direction so that $a\to b$ is an arc. This is possible since each square vertex has a neighbour in the other pair. The return then costs $R+2\le T-1$. If at least two are prescribed, for each one choose $a,b$ to include it and omit another. Indeed we use just one edge at each end and the two choices are independent. Even with three steps on the square the return costs at most $R+4\le T+1$. Lemma~\ref{expand} now gives diameter at most $T+3h\le B(n)$ by~\eqref{ind} when $st$ is absent and by $n=6+4h$ when $st$ is present. Consequently any two triangles of $J$ share an edge.

\par\smallskip\noindent We next exclude $K_{2,3}$. Let its bipartition be $\{u,v\},\{a,b,c\}$. An edge joining two of $a,b,c$ would make the remaining external edge a bridge. In each case expand all prescribed edges except the $h$ inside the subgraph being reduced.

If the three outside neighbours are distinct, contract the five vertices. With $h$ internal prescriptions the order decreases by $4+4h$. By reversal and relabelling assume that $a$ is the unique entrance. Use
\[
                      a\to\{u,v\}\to\{b,c\}.
\]
Lift a shortest path from the contracted graph, paying at most two steps in the new subgraph. For a start at $u$ or $v$ either exit is accessible in one step, so we may use the exit chosen by that shortest path. For a start at an exit take its external arc first. From one middle vertex to the other or to $a$, take two steps to leave, return to the contracted vertex and use at most one further step. Thus $T=d+3$ suffices. Each internal arc has a return of length at most $d+2$, as only one internal step besides the external route is needed.

If two outside neighbours coincide, include their common neighbour. This gives $\Trip-st$, possibly with $st$ added. Deleting $s,t$ leaves a square on which the neighbours of each end are opposite. The same reduction applies.

\subsection{An induced cycle whose deletion leaves a connected graph without bridges}\label{ss:choice}

An induced cycle whose deletion leaves a connected graph is called non-separating. Thomassen and Toft~\cite{TT} proved that a 3-connected graph has a non-separating induced cycle such that all cycles of the remaining graph belong to a single block. Here we need the complement itself to be bridgeless, and $J$ may have a two-edge cut. We give the details of the choice of the cycle.

\begin{lemma}\label{cycle}
The graph $J$ has an induced cycle $C$ of length at least four such that $J-C$ is connected and bridgeless.
\end{lemma}
\begin{proof}
We first find an induced 2-connected subgraph $B_0$ such that $J-V(B_0)$ is triangle-free, contains a cycle and has no nonempty vertex set with just two edges to its complement in $J$.

If $J$ is 3-edge-connected, take a shortest cycle for $B_0$. There is no diamond and at most one triangle. No outside vertex has two neighbours on $B_0$, since this would give a diamond, a shorter cycle or a $K_{2,3}$. Thus the nonempty complement has minimum degree at least two.

Otherwise take a minimal triangle-free shore $S$ of a two-edge cut. Such a shore exists since any two triangles share an edge. Write $s,t$ for the ends in $S$. A bridge of $J[S]$ would separate $s$ and $t$ and give a smaller shore. Hence $J[S]$ is 2-connected. For $\ell=d_{J[S]}(s,t)$ we have
\[
                              |S|>2\ell .
\]
For $\ell=1$ this is immediate. Otherwise each layer at distance $1,\ldots,\ell-1$ from $s$ separates $s$ from $t$, so has at least two vertices. The second layer has at least three. Indeed the two neighbours of $s$ are independent, both have degree three in $J[S]$, and two more common neighbours would give a $K_{2,3}$. This proves the inequality, including $\ell=2$ when $|S|\ge6$.

Take a shortest $s$--$t$ path $P$ in $J[S]$ and let $B_0$ be induced by $V(P)$ and the opposite shore. Each bridge of that shore separates its two attachments, so $P$ and the cut edges put all these bridges on cycles. Thus $B_0$ is bridgeless and hence 2-connected. Put $p=\ell+1$. Exactly $p$ edges join $P$ to $S\setminus V(P)$, since $P$ is induced. If $J[S\setminus V(P)]$ were a forest with $f\ge1$ components, counting these edges gives $p=|S|-p+2f$, contradicting $|S|>2\ell$. Minimality of $S$ gives the remaining property.

Now enlarge $B_0$ to a largest induced 2-connected subgraph $B$ containing it and leaving a cycle outside. Choose a shortest cycle $C$ outside $B$. It is induced and $c=|C|\ge4$. Suppose a component $A$ remains outside $B$ and $C$. It has at most one edge to $B$, since two give an ear enlarging $B$ while retaining $C$. The ends in $B$ would be distinct by cubicity. Hence every such component meets $C$ by an edge. If $A$ contains a cycle, at least two of the edges leaving $B$ avoid $A$, since $|\cut_J V(B)|\ge3$ by the choice of $B_0$. Joining their outside ends via $C$ and the other components gives an ear leaving a cycle in $A$, again impossible.

Thus $A$ is a tree. A leaf with no neighbour in $B$, or the sole vertex of $A$, has two neighbours on $C$. This gives a shorter cycle if $c\ge5$ and a triangle or a $K_{2,3}$ if $c=4$. Hence $J-C=B$.
\end{proof}

\subsection{Reduction of the graph outside the cycle to a smaller cubic graph}\label{sec:off}\label{ss:suppress}

Fix the cycle $C$ of Lemma~\ref{cycle} and let $c=|C|$. The third edge at a vertex of $C$ is called a \emph{spoke}. Expand all prescribed edges of $J$ except those on $C$ or among the spokes. Denote the resulting graph by $J^*$, its order by $N$, and the number of remaining prescriptions by $h$. Then $n=N+4h$. Put
\[
                       H=J^*-C,\qquad T=3N/4 .
\]
All the expansions just made lie in $J-C$, and expanding an edge on a cycle preserves bridgelessness. Thus $H$ is connected and bridgeless. It has minimum degree at least two, so the ends of the spokes in $H$ are distinct. We call these $c$ vertices the \emph{marked vertices}. They are exactly the vertices of degree two in $H$. A vertex is marked whether or not its spoke is prescribed. Our aim is to apply Lemma~\ref{expand} to $J^*$ with the above value of $T$.

If $H$ is a cycle, all its vertices are marked. Direct it cyclically, write $d_H$ for the resulting distances and put $M=c-1$. Then $T=3c/2=M+c/2+1$. Proceed directly to Section~\ref{sec:finish}, treating this case as having no sections.

Otherwise suppress all marked vertices. While the resulting cubic multigraph has more than two vertices and has parallel edges $uv$, delete $u,v$ and join their other neighbours by a new edge. These neighbours are distinct, since otherwise the remaining edge at their common neighbour would be a bridge. Each operation preserves connectedness and bridgelessness, as is seen by shortening cycles. A loop in a cubic graph of order at least two would also imply a bridge.

Let $K$ be the final cubic multigraph and $k$ its order. If $K$ is simple, take a strong orientation of diameter $d\le B(k)$ by minimality. Then $d\ge3$, since a vertex of outdegree one can reach at most three other vertices in two steps, and we have already considered $K_4$. If $K$ has two vertices and three parallel edges, orient two edges in one direction and one in the other, giving $d=1$.

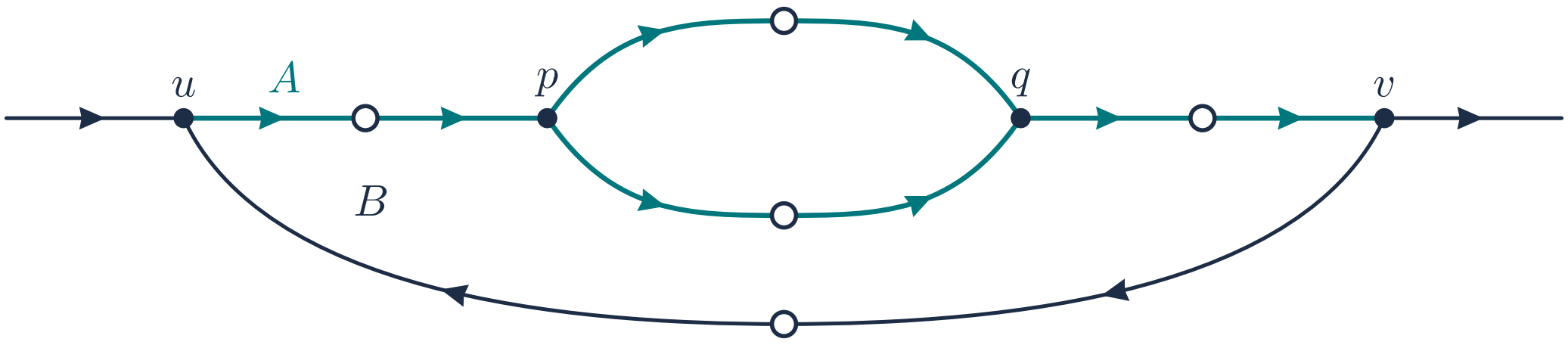
\begin{figure}[htbp]
\centering
\begin{tikzpicture}[diagram]
  \foreach \name/\pos in {u/-5.25,a/-3.66,p/-2.07,q/2.07,e/3.66,v/5.25}
    \coordinate (\name) at (\pos,0);
  \coordinate (b) at (0,.85); \coordinate (c) at (0,-.85);
  \coordinate (f) at (0,-1.80);
  \draw[directed] (-6.80,0)--(u);
  \draw[directed] (v)--(6.80,0);
  \foreach \m/\n in {u/a,a/p,q/e,e/v} \draw[focus] (\m)--(\n);
  \foreach \n/\h in {b/.85,c/-.85}{
    \draw[focus] (p) .. controls (-1.49,\h) and (-.83,\h) .. (\n);
    \draw[focus] (\n) .. controls (.83,\h) and (1.49,\h) .. (q);
  }
  \draw[directed=.52] (v) .. controls (4.55,-1.51) and (2.02,-1.80) .. (f);
  \draw[directed=.52] (f) .. controls (-2.02,-1.80) and (-4.55,-1.51) .. (u);
  \foreach \n in {u,p,q,v}{
    \node[point] at (\n) {};
    \node[above=4pt] at (\n) {$\n$};
  }
  \foreach \n in {a,b,c,e,f} \node[markpoint] at (\n) {};
  \node[accentlabel,above=5pt] at (-4.37,0) {$A$};
  \node at (-3.61,-.72) {$B$};
\end{tikzpicture}
\caption{An outer section with ends $u,v$. The open circles are marked vertices. Both branches of the section with ends $p,q$ are directed towards $q$. The lower branch of the outer section is directed back to $u$.}\label{fig:section}
\end{figure}

Undoing these operations replaces each arc of $K$ by a sequence of subgraphs between its ends, in the order of the arc. More precisely, a sequence is empty or consists of terms of the following two kinds.
\begin{enumerate}[label=(\roman*)]
\item A term may consist of a single marked vertex.
\item A pair $u,v$ deleted together provides a term $X$ with ends $u,v$ and two branches between them. The interior of each branch is again a sequence. An empty sequence gives the edge $uv$.
\end{enumerate}
The ends of successive terms are joined by single edges, as are the first and last terms to the corresponding ends of the original arc. Direct these joining edges in the order of the sequence. An empty sequence leaves the original arc unchanged. We call a term of the second kind a \emph{section}. A section is \emph{simple} if neither branch contains another section. Every section contains a marked vertex, since at the innermost level the two branches cannot both be empty in the simple graph $H$. A section contained in no other section is an \emph{outer section}. Figure~\ref{fig:section} gives an example.

For a section or a sequence $X$, let $r(X)$ be the number of marked vertices in $X$ and $q(X)$ the number of pairs deleted in forming $K$ that are contained in $X$, including nested pairs. Define
\[
             w(X)=r(X)+\tfrac32q(X).
\]
In particular, if $A,B$ are the two branch interiors of a section $X$, then $w(X)=w(A)+w(B)+3/2$. Let $q_0$ be the total number of deleted pairs, and $W$ the sum of the weights of the sequences on the edges of $K$. Thus
\begin{equation}\label{weights}
 W=c+\tfrac32q_0,\qquad N=k+2q_0+2c,\qquad
 T=\tfrac34 k+W+\tfrac c2.
\end{equation}
Put $M=d+W$. We shall use
\begin{equation}\label{budget}
            T\ge M+c/2,\qquad T=M+c/2+1/2\quad\text{if } k=2.
\end{equation}
We retain half-integers in the estimates and round down only at the end.

\subsection{Directed distances outside the cycle}\label{ss:through}
The cost of passing through a term or sequence is the number of its vertices used, including the ends. This is the increase in length when we lift a path from $K$. Write $t(X)$ for the minimum passage cost and $s(X)=w(X)-t(X)$ for the saving. Stopping at $z$ or starting there gives the two \emph{end costs}, from the entrance to $z$ and from $z$ to the exit, respectively. These too are minimum vertex counts within $X$. Passage costs add along a sequence. An entrance cost uses the preceding terms in full and the term containing $z$ in part, and dually for an exit cost. An empty sequence has cost and weight zero.

At a nonsimple outer section direct one branch forward and one back. In each section immediately inside it direct both branches forward, and continue alternating the two rules by depth. At a simple outer section direct both branches forward. Directions are always relative to the containing branch.

In Figure~\ref{fig:section}, for instance, the section between $p$ and $q$ costs three vertices to cross. Thus $t(A)=5$, $w(A)=11/2$ and $t(B)=w(B)=1$. The whole section has weight eight. It costs seven vertices to cross, but eight to reach the mark on $B$ from $u$.

\begin{lemma}\label{local}
The branch directions can be chosen so that every outer section $X$ has passage and end costs at most $w(X)$. In each direction at most one mark of $X$ has end cost greater than $w(X)-1$.
\begin{enumerate}[label=(\roman*)]
\item If $X$ is simple, it saves at least $1/2$ on a passage and at either end.
\item Otherwise $X$ is strong of diameter at most $w(X)+1$. Both end costs of a mark on the forward branch are at most $w(X)-1/2$. If $s(X)\le1/2$, both end costs of every mark are at most $w(X)-1$.
\end{enumerate}
\end{lemma}
\begin{proof}
We verify the two rules by induction from the innermost sections outwards. For the rule with a return branch we prove (ii) for every nonsimple section, and use a separate bound for a simple one. We may reverse a branch with all its contents without changing its passage cost. It suffices by reversal to consider entrance costs.

\casehead{A simple section with oppositely directed branches}
For a simple section $X$ used this way inside another, take the shorter branch forward, breaking ties arbitrarily. With $r$ marks this gives a directed cycle of $r+2=w(X)+1/2$ vertices and a passage costing at most $2+\lfloor r/2\rfloor\le w(X)$. Only the predecessor of the entrance costs $w(X)+1/2$ to reach. This is the only rule allowing an excess at an end.

\casehead{Two forward branches}
Let $Y$ be such a section. The sections immediately inside $Y$ are strong by induction, with passage costs at most their weights. Using the branch of smaller weight gives
\[
 s(Y)\ge \max\{w(U),w(V)\}-1/2,
\]
where $U,V$ are the branch interiors. This is at least $1/2$, and at least two if $Y$ is nonsimple. Indeed a nonempty branch interior weighs at least one and one containing a section weighs at least $5/2$. Reaching an interior vertex costs at most the weight of its branch interior plus one for the entrance and possibly $1/2$ in the term containing the target. Thus the cost is at most $w(Y)$. Equality for a mark requires the other branch to be empty inside and the final term on the chosen branch to be a simple directed cycle, with the unique extremal mark just described. For simple $Y$ all end costs are at most $w(Y)-1/2$. An entrance cost at a mark can exceed $w(Y)-1$ only for the final mark of one branch when the other has no marks.

For a pair in $Y$ we can either join it internally or take the two portions leading to the exit and from the entrance. For vertices in distinct terms use the direct route when they occur in forward order on one branch. Otherwise the initial and final portions use disjoint terms. Thus at most $w(Y)+3/2$ vertices suffice, allowing both ends of $Y$ and two excesses of $1/2$. Inside a common inner section $Z$, induction gives at most $w(Z)+2$ vertices, also sufficient. For simple $Y$ the bound improves to $|V(Y)|=w(Y)+1/2$.

\casehead{A nonsimple section with oppositely directed branches}
Let $A,B$ be the branch interiors, choosing $A$ forward with $s(A)\ge s(B)$. Since some term is a section with both branches forward, $s(A)\ge1/2$. The passage and the entrance costs on the two branches satisfy
\begin{equation}\label{cost}
 t(X)=2+t(A),\qquad
 a_A\le1+w(A),\qquad a_B\le 2+t(A)+w(B).
\end{equation}
Here $a_A,a_B$ are the maximum entrance costs in the indicated interiors measured from the entrance of $X$, with maximum zero for an empty interior. The first two bounds are at most $w(X)$, with $a_A\le w(X)-1/2$. On $B$ the bound is $w(X)+1/2-s(A)\le w(X)$. For internal distances follow the branches cyclically. Distinct terms cost at most their weights in total, with the two ends of $X$ added. Only a common term can cost an extra $3/2$, as just proved. Thus at most $w(A)+w(B)+2+3/2=w(X)+2$ vertices suffice.

In either interior at most one mark has entrance cost equal to the weight of that interior. It must occur in the final term, which is either a single mark or a section with both branches forward. If $B$ is empty, only such a mark in $A$ can cost more than $w(X)-1$ in $X$. Otherwise only a mark in $B$ can do so, and by half-integrality its cost within $B$ is at least $w(X)-1/2-2-t(A)=w(B)+s(A)-1$. For $s(A)\ge1$ this gives uniqueness. For $s(A)=1/2$, we have $s(B)\le1/2$, so $B$ contains at most one section, necessarily simple. Only the final term of $B$ can contribute, again giving at most one mark by the simple case.

Finally $s(X)=w(B)+s(A)-1/2$. If $s(X)\le1/2$, then $B$ is empty and $s(A)\le1$. Thus $A$ contains at least one section and all such sections are simple. Such a section saves $1/2$ or more whether traversed, used at an end or omitted. Every mark therefore costs at most $1+w(A)-1/2=w(X)-1$.
\end{proof}

We now refer only to outer sections. A mark outside all of them is called \emph{single}. Every vertex in a sequence is reachable from its entrance and can reach its exit, so the resulting orientation of $H$ is strong. Write $d_H$ for its distances.

\begin{lemma}\label{offbound}
For all $x,y\in V(H)$ we have $d_H(x,y)\le M+1/2$. If $d_H(x,y)>M$, both ends lie in one simple section $F$, all other sections have zero saving, and the route below uses every vertex of $F$. For fixed $x$ at most one mark $y\ne x$ has $d_H(x,y)>M$, and at most one has $d_H(y,x)>M$. For marks outside the section of $x$ (all marks if $x$ lies in none), both assertions hold with $M-1$ in place of $M$.
\end{lemma}
\begin{proof}
First suppose that the endpoints do not lie in a common section. From a point on the sequence replacing $p\to q$ go first to $q$, and for a target on the sequence replacing $p'\to q'$ finish from $p'$. Between these portions lift a shortest path in $K$. It uses neither arc. Omit the corresponding portion for an endpoint in $K$. For endpoints in different terms of one sequence, go directly forward if possible, and otherwise use disjoint end portions. Lemma~\ref{local} gives $d+W=M$ steps, less any savings in the terms traversed, used at an end or omitted.

A nonsimple section $X$ has internal diameter at most $w(X)+1\le M-1$, since $d\ge3$ or $k=2$ and at least two edges of $K$ carry terms by simplicity of $H$. In a simple section $F$, go forward if possible. Otherwise the two portions of the external route in $F$ together use at most $w(F)+1/2$ vertices. To exceed $M$ all of them are necessary and no saving elsewhere is possible, by half-integrality.

For fixed $x$ there is at most one terminal mark giving such full coverage. If only one branch has marks, the target must immediately precede $x$ there. With two nonempty branches $x$ must be first on one and the target last on the other. Reversal gives the other assertion.

Finally, suppose two marks outside the section of $x$ are at distance greater than $M-1$ from $x$. Both routes visit every single mark. Neither target is single, as it would be reached earlier on the way to the other. Their entrance costs force distinct sections by Lemma~\ref{local}. Each saves less than one both at its target and in passage to the other. By Lemma~\ref{local}(ii) both are simple, so together they save at least one, a contradiction. Reverse all arcs for the other direction.
\end{proof}

\subsection{Directed distances to and from the cycle}\label{sec:finish}

If $H$ is a cycle then $\diam(\vec H)=M$ and the inequality in~\eqref{budget} still holds. Write $\bar x$ for the vertex of $C$ joined to a mark $x$. Number $C$ from $0$ to $c-1$ in cyclic order, with mark $z_i$ at $i$. Direct $C$ in this order. Pair consecutive positions $(0,1),(2,3),\ldots$, directing the first spoke of each pair into $C$ and the second out. For odd $c$ the last spoke also points out. A cycle edge has a return of length $c-1\le T-1$. For either spoke in $(i,i+1)$ the return costs at most $2+d_H(z_{i+1},z_i)$. For the extra exit use $3+d_H(z_{c-1},z_{c-3})$. Each spoke return uses just two spokes and costs at most $T+2$. By Lemma~\ref{expand} three or more prescribed spokes need no further attention. For two, keep them out of the same pair, counting $(c-3,c-1)$ as a pair for this purpose when $c$ is odd. For one, we must give it a return of length at most $T-1$.

\parthead{Cycles of length at least six}{longcycles}
Between $H$ and $C$ we add at most two steps to a distance in $H$, except for reaching $c-1$ from $H$ when $c$ is odd, which may take three. Thus Lemma~\ref{offbound} gives diameter at most $T$ for $c\ge6$, since $T-M\ge3$ for even $c$ and $T-M\ge7/2$ for odd $c$. Two prescribed spokes can be separated by rotating the numbering. At most $\lfloor c/2\rfloor$ rotations pair two given adjacent spokes and at most one pairs two at distance two. For a single prescribed spoke put it at $0$ and choose the direction giving $d_H(z_1,z_0)\le M$ by Lemma~\ref{offbound}. The return costs at most $M+2\le T-1$.

\parthead{Cycles of length five}{fivecycles}
Here $T\ge M+5/2$. Call a mark $z$ \emph{good} if $d_H(x,z)<M$ for every $x\in V(H)$. Putting it at $2$ gives diameter at most $T$, since reaching $4$ takes at most $M-1/2+3$ steps. With two prescribed spokes we can separate them. If $2$ is prescribed put the other at $0$ or $1$, and otherwise the two choices for $\{0,1\}$ are disjoint. A unique prescription at $2$ or $3$ has a return of length at most $M-1/2+2$.

Thus any good mark suffices, with the choice restricted for a unique prescription to the three marks at that spoke and its neighbours.

\casehead{At least one simple section}
We can make one of any three marks good. Suppose one of them lies in a simple section $F$ with at least two marks. Direct $F$ cyclically with the shorter branch forward. If the return branch has at least two marks, reversing $H$ exchanges its first and last marks. If each branch has one mark, we may choose either branch forward. Thus our mark need not be the predecessor of the entrance. Its entrance cost and the internal diameter are at most $w(F)-1/2$, so it is good. The bound $M+1/2$ for all distances persists, since a passage saves at least $1/2$ and only an end in $F$ can incur the new excess of $1/2$.

Otherwise each simple section contains at most one of the three marks. Any route in Lemma~\ref{offbound} of length at least $M$ must start and end in the same simple section. Indeed the excess there is at most $1/2$, and every other simple section saves at least $1/2$. Thus if any mark fails to be good there are at most two simple sections, leaving one of our three marks good.

\casehead{No simple section}
Now $\diam(\vec H)\le M$. If $H$ is a cycle or $k=2$ then $T\ge M+3$, and we can proceed as for $c\ge6$. Hence $M\ge8$. Assume at least three marks fail to be good. We claim that every such mark is single.

A route attaining $M$ in Lemma~\ref{offbound} uses every term at full weight. At most one mark in a section $X$ can be its target, since this requires full entrance cost. Thus two of the three are outside $X$. If $s(X)>0$, routes attaining $M$ to both must start in $X$. Both spend $w(X)-1$ steps reaching its unique exit. We may interchange their starting vertices, since every path out of $X$ uses that exit. Thus a single vertex $x$ satisfies $d_H(x,y)=M$ for both targets $y$, contradicting Lemma~\ref{offbound}. Hence $s(X)=0$ and all its marks are good by Lemma~\ref{local}(ii).

A numbering also suffices for the diameter if $z_0$ is single and $d_H(z_0,z_2)\ge3$. Only $d_H(x,z_2)=M$ needs attention. The route of Lemma~\ref{offbound} then visits $z_0$ at least three steps before $z_2$. Entering at $0$ reaches $4$ in at most $M-3+1+4=M+2$ steps. For two single marks at least one of their directed distances is at least three. Otherwise they lie on a triangle or a square. A triangle with two marks or a square with three has at most one edge leaving it. A square with two opposite marks would put them in a section on suppression since $k>2$.

Unless there is exactly one prescribed spoke we need consider only the case when all five marks are single and none is good. Each unordered pair of nonadjacent positions gives one order of $z_0,z_2$ that works. Thus at least five numberings suffice, and two prescriptions exclude at most four.

For one prescription list the marks cyclically as $v_0,\ldots,v_4$ starting there, and write $d_{ij}=d_H(v_i,v_j)$. We may assume $v_4,v_0,v_1$ are single and none is good. If $d_{01},d_{04}<M$, put $v_0$ at $1$, choosing the direction as above. Otherwise take $d_{04}=M$ by symmetry. This route visits $v_1$, so $d_{01}<M$. As $v_1$ is not good, some shortest path of length $M$ to it visits both $v_0$ and $v_4$. It must visit $v_4$ first, so $d_{40}<M$.

Number in decreasing order of subscripts modulo five, starting at $v_i$. If $v_3$ is good take $i=0$, so $z_2=v_3$. Otherwise $v_0,v_3,v_1$ are all single. Since
\[
                     d_{03}+d_{31}+d_{14}\ge d_{04}=M\ge8,
\]
some $i\in\{0,3,1\}$ gives $d_H(z_0,z_2)=d_{i,i-2}\ge3$. The return costs $2+d_{40}$ for $i=0$ and $2+d_{01}$ for $i=3,1$.

\parthead{Cycles of length four}{fourcycles}
Here $T\ge M+2$. We first use the same pairing rule with alternate entrances and exits. Write $u,v$ for the entrance and exit of a simple section $F$ with $m$ marks, so that $w(F)=m+3/2$.

\casehead{At most one mark on each branch of every simple section}
For each mark $x$ at most one mark $y$ has $d_H(x,y)>M-1$, and likewise by reversal. This follows from Lemma~\ref{offbound} for targets outside its section, and directly if $H$ is a cycle. Inside a nonsimple section the diameter is at most $M-1$. If $x$ shares a simple section with another mark, its exit cost saves $3/2$, so only that other mark can qualify.

Thus we need only choose the two entrances so that either direction of $C$ gives diameter at most $M+2$. We can then separate two prescribed spokes or pair a unique one with a neighbour giving a return of length at most $(M-1)+2$.

Any alternation works unless some distance in $H$ exceeds $M$. By Lemma~\ref{offbound} such a pair lies in the unique simple section $F$. Its route uses all of $F$ and traverses every other term at full weight on the way from $v$ back to $u$. Thus the only possible pairs, writing $x,y$ for the marks present, are
\[
           (v,x),(x,u)\quad(m=1),\qquad (x,y),(y,x)\quad(m=2).
\]
If $m=2$ and $x,y$ have opposite attachments, make both spokes incoming. Instead of going from one mark to the other to enter $C$, enter immediately.

Otherwise two marks outside $F$ have adjacent attachments. Name them $p,q$ in order of their terms from $v$ to $u$, breaking ties arbitrarily. Make $p$ incoming and $q$ outgoing and alternate. Stopping at $p$ or starting at $q$ saves at least one outside $F$, by omitting the other term or, in a common term, by Lemma~\ref{local}(ii) since its saving is zero.

Only a distance exceeding $M$ followed or preceded by two steps can cause trouble. To reach $C$ in this case enter at $p$, and to leave it use $q$. In the displayed pairs this retains just $m$ vertices of $F$, saving $3/2$. Even allowing three edges on $C$ the length is at most $M-1-3/2+1+3\le M+2$.

\begin{figure}[htbp]\centering
\begin{tikzpicture}[diagram]
  \foreach \side in {0,1}{
    \begin{scope}[shift={(7.46*\side,0)}]
      \coordinate (u) at (-2.91,0); \coordinate (v) at (2.91,0);
      \ifnum\side=0
        \def\dist{.80}
        \coordinate (a) at (-\dist,1.16); \coordinate (b) at (\dist,1.16);
        \coordinate (p) at (-\dist,2.76); \coordinate (q) at (\dist,2.76);
        \draw[focus] (a)--(b); \draw[focus] (p)--(q);
        \draw[focus] (a)--(p); \draw[focus] (q)--(b);
      \else
        \def\dist{1.13137}
        \coordinate (a) at (-\dist,1.66); \coordinate (b) at (\dist,1.66);
        \coordinate (p) at (0,2.79137); \coordinate (q) at (0,.52863);
        \draw[focus] (a)--(p); \draw[focus] (p)--(b);
        \draw[focus] (a)--(q); \draw[focus] (q)--(b);
      \fi
      \coordinate (x) at (-\dist,0); \coordinate (y) at (\dist,0);
      \draw[directed] (u)--(x); \draw[directed] (x)--(y); \draw[directed] (y)--(v);
      \draw[directed=.515] (v) .. controls +(-.55,-1.24) and +(.55,-1.24) .. (u);
      \draw[focus] (x)--(a); \draw[focus] (b)--(y);
      \foreach \n in {u,v,p,q,a,b} \node[point] at (\n) {};
      \foreach \n in {x,y} \node[markpoint] at (\n) {};
      \node[left=4.2pt] at (a) {$\bar x$}; \node[right=4.2pt] at (b) {$\bar y$};
      \node[above=4pt] at (u) {$u$}; \node[above=4pt] at (v) {$v$};
      \node[below=5pt] at (x) {$x$}; \node[below=5pt] at (y) {$y$};
    \end{scope}
  }
  \pgfresetboundingbox
  \path[use as bounding box] (-3.16,-.98) rectangle (10.62,2.91);
\end{tikzpicture}\par
\caption{Restoring a square when two marks lie on one branch of $F$. Their attachments may be adjacent (left) or opposite (right). The other two spokes are omitted.}\label{fig:sqshort}
\end{figure}
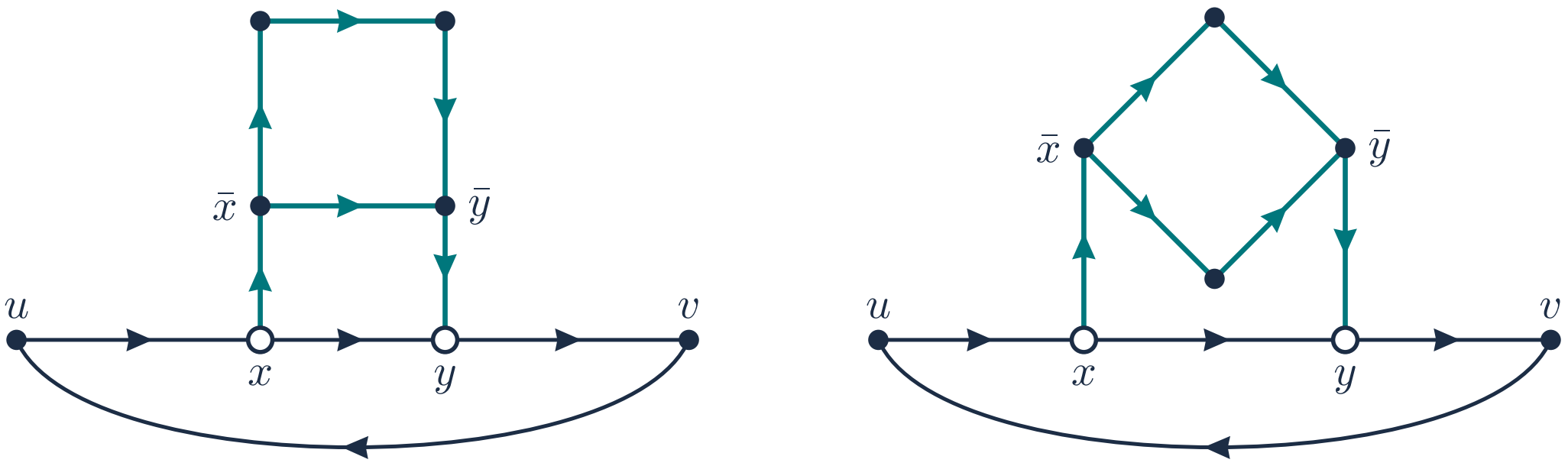

\casehead{Two or more marks on one branch of a simple section $F$}
Let $x,y$ be its first and last marks. Direct this branch from $u$ to $v$, the other back to $u$, and both paths on $C$ from $\bar x$ to $\bar y$. Add $x\to\bar x$ and $\bar y\to y$ as in Figure~\ref{fig:sqshort}.

Every vertex of $C$ is within two steps from $\bar x$ and within two steps of $\bar y$. Regard $F$ and $C$ as one section. A passage costs at most $m+2$ vertices and either end at most $\max\{m+2,5\}$, since $x$ follows $u$ and $y$ precedes $v$. The excess over $w(F)$ is at most $1/2$ in passage and $3/2$ at an end. Thus distances with an end outside are at most $M+3/2$ by the proof of Lemma~\ref{offbound}, since an excess elsewhere requires both ends in another section.

Internal distances are at most $m+5$. Between $C$ and $F$ use one spoke and at most two edges of $C$. For a pair not joined within $C$ go via $\bar y,y$ round $F$ to $x,\bar x$. The portions on $C$ total at most two steps, as a larger sum would put the pair in forward order on the same path. The $y$--$x$ portion in $F$ has length at most $m+1$. Now $m+5\le T-1$ since $W\ge11/2$ and $d\ge3$, or if $k=2$ since $m\le3$ by simplicity and $T\ge9$.

Thus further internal spokes may be directed arbitrarily. For an outside mark $p$ take $\bar p\to p$ if $\bar x\to\bar p$ is present, and $p\to\bar p$ otherwise, when $\bar p\to\bar y$ is present. The return via $x$ or $y$ uses four vertices of the enlarged section, giving at most $M+4-w(F)\le T-1$ steps.

Thus $\diam(\vec G)\le T+3h=3n/4$, contradicting minimality and proving Theorem~\ref{main}.\qedend

\section{Oriented diameter of bridgeless subcubic graphs}\label{sec:subcubic}
\begin{proof}[Proof of Corollary~\ref{sub}]
For a cycle or singleton the result is immediate. Otherwise apply Section~\ref{ss:suppress} to the $h$ vertices of degree two, orienting $K$ by Theorem~\ref{main} or with diameter one if $k=2$. Since $n=k+2q_0+h$, Lemma~\ref{offbound} gives
\[
        \od(G)\le d+W+\tfrac12
       \le \tfrac34k+h+\tfrac32q_0+\tfrac12
       =\frac{3n+h+2}{4}.\qedhere
\]
\end{proof}

Unless there is exactly one simple outer section, Lemma~\ref{offbound} gives $\lfloor(3n+h)/4\rfloor$.

\pagebreak[3]\begin{samepage}
\section{A conjecture for Hamiltonian graphs of given minimum degree}\label{sec:conj}
For $\delta\ge4$, a cyclic chain of $k\ge2$ copies of $K_{\delta+1}-st$ is $\delta$-regular and Hamiltonian. Its oriented diameter is $3k-1$. From an entrance to the preceding exit we need at least $2k+(k-1)$ steps. Direct the joining edges cyclically and each copy from its entrance through the middle clique to its exit. Split the clique into three nonempty sets and direct the edges between them cyclically. The remaining edges are arbitrary. Within the clique three steps suffice. Between copies we need at most $3k-1$ steps. In one copy the external route from exit to entrance costs $3k-2$, with at most one further step needed for any other pair using it.

\begin{conjecture}
For every simple Hamiltonian graph $G$ of order $n$ and minimum degree $\delta$,
\[
                   \od(G)\le\left\lfloor\frac{3n}{\delta+1}\right\rfloor .
\]
\end{conjecture}
\end{samepage}

\medskip
\noindent\textbf{Declaration of generative AI use.}
The authors used OpenAI's ChatGPT to assist with mathematical derivations, supplementary computational checks and the exposition of the proofs. The proofs do not rely on computer enumeration. The authors take full responsibility for the mathematical results and the final text.

\end{document}